\documentclass[11pt]{amsart}

\usepackage[margin=1in]{geometry}
\usepackage[T1]{fontenc}
\usepackage{lmodern}
\usepackage{amsmath,amssymb,amsthm}
\usepackage{microtype}
\usepackage{needspace}
\usepackage{xcolor}
\usepackage[pagebackref,colorlinks,linkcolor=red,citecolor=blue,urlcolor=blue,hypertexnames=true]{hyperref}
\hypersetup{pdftitle={Extremal properties of outer polynomial factors},
  pdfauthor={Scott McCullough}}

\swapnumbers
\newtheorem{theorem}{Theorem}[section]
\newtheorem{proposition}[theorem]{Proposition}
\newtheorem{lemma}[theorem]{Lemma}
\newtheorem{corollary}[theorem]{Corollary}
\theoremstyle{definition}
\newtheorem{example}[theorem]{Example}
\theoremstyle{remark}

\makeatletter
\let\c@equation\c@theorem
\makeatother

\newcommand{\C}{\mathbb C}
\newcommand{\R}{\mathbb R}
\newcommand{\Md}{\mathcal M_d}
\newcommand{\Mm}{\mathcal M_m}
\newcommand{\Hd}{\mathcal H_d}
\newcommand{\Pp}{\mathcal P_p}
\newcommand{\tr}{\operatorname{tr}}
\newcommand{\rank}{\operatorname{rank}}
\newcommand{\ran}{\operatorname{ran}}

\title{Extremal properties of outer polynomial factors}
\author{Scott McCullough}
\address{Department of Mathematics, University of Florida,
  Gainesville, Florida 32611-8105}
\email{sam@math.ufl.edu}
\date{Revised version, November 27, 2026}
\subjclass[2000]{Primary 47A68; Secondary 47A57}
\keywords{Spectral factorization, outer factor, Hankel matrix,
  symmetric functions}
\thanks{The original research was supported by NSF grant DMS-9970347.}

\begin{document}

\begin{abstract}
If $p(s)$ is a nonnegative polynomial of degree $2d$, then its outer factor
$q(s)$ has the property that the magnitude of each of its coefficients is
at least as large as the magnitude of the corresponding coefficient of any
other scalar factor. In fact, this extremal property holds over vector-valued
factorizations $r(s)^*r(s)=p(s)$. Under strict positivity, equality at an
interior coefficient characterizes the outer and $*$-outer scalar factors
up to a unimodular constant. Examples explain the need for an additional
hypothesis in this equality statement and disprove a proposed rank-one
decomposition of positive extensions. Corollaries include a result for
elementary symmetric functions and complex conjugate pairs.
\end{abstract}

\maketitle

\setcounter{section}{-1}
\section{Introduction}

This article updates the published paper~\cite{Published}. The main
correction concerns the equality statement in the moreover part of
Theorem~\ref{thm:main},  for which the nonnegativity hypothesis $p\geq0$
is replaced by the strict positivity hypothesis $p>0.$ Example~\ref{ex:equality}
shows that a double root is problematic 
 and thus strict positivity is required. I thank 
Hugo Woerdeman for questioning the stronger claim.  The coefficient
by coefficient inequality in Theorem~\ref{thm:main}  remains valid for $p\geq0$ and is now stated
separately as Corollary~\ref{cor:nonnegative}. In addition, small
corrections have been made, further details have been supplied, and
simpler proofs of some statements have been given. The changes are
described in Section~\ref{sec:changes}.   The use of AI in the revision
is described at the end of this introduction.

Let $p(z)=\sum_{j=0}^{2d}p_jz^j$ denote a monic polynomial of degree $2d$
in the complex variable $z$, where $d\geq2$. The polynomial $p$ is
\emph{nonnegative} if $p(s)\geq0$ for all real $s$, and \emph{strictly
positive} if $p(s)>0$ for all real $s$. In the nonnegative case it is well
known and easily seen that there exists a polynomial $r$ of degree $d$
with complex coefficients such that $\overline{r(s)}r(s)=p(s)$ for real $s$.
Since $p$ is real-valued on the real line, its zeros come in complex
conjugate pairs, say $z_j^\pm=\alpha_j\pm i\beta_j$, $j=1,\ldots,d$,
where the $\beta_j$ are chosen to be nonnegative and zeros are counted
with multiplicity. Every real zero has even multiplicity. The polynomial
\begin{equation}\label{eq:outer}
 q(z)=(z-z_1^-)(z-z_2^-)\cdots(z-z_d^-)
\end{equation}
has all its zeros in the closed lower half-plane, and
$q^*(z)=\overline{q(\overline z)}$ has all its zeros in the closed upper
half-plane. The polynomials $q$ and $q^*$ are called the outer and
$*$-outer factors of $p$, respectively.

The outer and $*$-outer factors give rise to the factorization
$q^*(z)q(z)=p(z)$, since both sides are monic polynomials of degree $2d$
with the same zeros. Substituting real $s$ for $z$ gives
\begin{equation}\label{eq:scalar-factorization}
 \overline{q(s)}q(s)=p(s).
\end{equation}
A vector-valued polynomial $r(z)=\sum_{j=0}^dr_jz^j$, with $r_j\in\C^\ell$,
is a \emph{factor} of $p$ if
\begin{equation}\label{eq:vector-factorization}
 r(s)^*r(s)=\langle r(s),r(s)\rangle=p(s)
\end{equation}
for real $s$. We may assume, without loss of generality, that $\ell\leq d+1$,
by choosing $\C^\ell$ to be the span of the coefficients. When $\ell=1$,
$r$ is called a scalar factor. Every monic scalar factor is obtained by
choosing a point $w_j$ from each pair $\{z_j^+,z_j^-\}$ and forming
$\prod_{j=1}^d(z-w_j)$. If pairs are repeated, different labeled choices
can give the same factor. An arbitrary scalar factor is a unimodular
multiple of a monic scalar factor.

When $p$ is strictly positive and $r$ is monic and scalar, these choices
immediately give $|r_1|\leq|q_1|$ and $|r_{d-1}|\leq|q_{d-1}|$, with
equality in either inequality if and only if $r=q$ or $r=q^*$. The main
result extends the coefficient inequality to every interior coefficient
and to vector-valued factors.

\begin{theorem}\label{thm:main}
Suppose $p(s)>0$ for every real $s$. If $r=\sum_{j=0}^dr_jz^j$ is a
factor of $p$, then, for each $1\leq m\leq d-1$,
\[
 r_m^*r_m\leq |q_m|^2.
\]
Moreover, if $r$ is a scalar factor and equality holds for one such $m$,
then
\[
 r=\lambda q\quad\text{or}\quad r=\lambda q^*,\qquad |\lambda|=1.
\]
In particular, if $r$ is monic, then $r=q$ or $r=q^*$.
\end{theorem}

The coefficient inequality remains true for nonnegative $p$, as shown in
Corollary~\ref{cor:nonnegative}. The equality conclusion need not remain
true in that case; see Example~\ref{ex:equality}.
At the endpoint coefficients one always has
$r_0^*r_0=p_0=|q_0|^2$ and $r_d^*r_d=1=|q_d|^2$.

Let $\Md$ denote the $(d+1)\times(d+1)$ matrices with complex entries.
We index $\Md$ using $0\leq j,k\leq d$ and $x\in\C^{d+1}$ using
$0\leq j\leq d$. Let $\Hd$ denote the Hankel matrices in $\Md$. The proof
of Theorem~\ref{thm:main} depends upon the observation that $p$ defines a
positive linear functional $\phi_p$ on $\Hd$, that factors of $p$
correspond to positive extensions of $\phi_p$ to all of $\Md$
\cite{McCullough}, and the representation theorem of Curto and Fialkow
\cite{CurtoFialkow} for positive semidefinite Hankel matrices. While far
from new \cite{Lindquist}, this point of view, admitting vector-valued
(nonsquare) factors and identifying factors with positive semidefinite
matrices, makes it possible to think of the factors as closed with respect
to convex combinations.

Several classical results also point to the extremal nature of outer
factors and provide contrast with Theorem~\ref{thm:main}. The book of
Rosenblum and Rovnyak \cite{RosenblumRovnyak} contains elegant treatments
of these topics. First, if $r$ is a scalar factor and $z$ is in the upper
half-plane, then $|r(z)|\leq|q(z)|$. The inequality remains true for
vector-valued factors $r$ and can be proved with an easier version of the
proof of Theorem~\ref{thm:main}. In the case of spectral factorization on
the unit circle, the discrete time case, a result of Carath\'eodory
(Theorem A of Section 5.9 in \cite{RosenblumRovnyak}) says, for each $k$,
that the sum of the squares of the first $k$ terms of the outer factor
dominates the sum of the squares of the first $k$ terms of any other
factor. The analogue of this result for the real line, the continuous
time case (Theorem C of Section 5.10 in \cite{RosenblumRovnyak}), says
that the integral of the norm squared up to time $t$ of an output of the
outer factor dominates the corresponding integral for the output of any
other factor with the same input. The coefficient inequality may thus be
viewed as giving a discrete time condition for the continuous time case.

Restricting Theorem~\ref{thm:main} to scalar factors and taking limits
yields a corollary stated in terms of elementary symmetric functions and
complex conjugate pairs.

\begin{corollary}\label{cor:symmetric}
Let $f_1,\ldots,f_d$ denote the elementary symmetric functions on $d$
variables and suppose $z_j^\pm$, $j=1,\ldots,d$, are complex conjugate
pairs, where $z_j^+$ has nonnegative imaginary part. For each
$1\leq k\leq d$ and each choice $w_j\in\{z_j^+,z_j^-\}$,
\[
 |f_k(w_1,\ldots,w_d)|\leq|f_k(z_1^+,\ldots,z_d^+)|.
\]
\end{corollary}

\begin{proof}
If all the imaginary parts are positive, the inequalities for $k<d$
follow from Theorem~\ref{thm:main} applied to
$p(z)=\prod_j(z-z_j^+)(z-z_j^-)$. The general case follows by replacing
each $\beta_j$ by $\beta_j+\varepsilon$ and letting
$\varepsilon\downarrow0$. For $k=d$, both sides are
$\prod_j|z_j^+|$.
\end{proof}

The body of the paper follows the original organization of \cite{Published}. Section~\ref{sec:prelims}
contains preliminary results about extensions of positive maps, positive
functionals on matrix spaces, and positive Hankel matrices. The latter
representation has the familiar look of a systems theory realization:
its finite part has entries $\gamma^*A^{j+k}\gamma$, with $A=A^*$, but
in general a separate atom at infinity is needed. Analogues of the finite
realization in several noncommuting variables play an important role in
\cite{Helton,McCullough}. The connection between factorizations and
positive extensions is detailed in Section~\ref{sec:2}. Low-rank maximizing
extensions are the topic of Section~\ref{sec:3}. Section~\ref{sec:4} proves
Theorem~\ref{thm:main}, extends the inequality to nonnegative $p$, and
gives a counterexample to the unrestricted equality statement. Section~\ref{sec:5}
contains further remarks and a counterexample to the proposed rank-one
decomposition of positive extensions. Section~\ref{sec:changes} summarizes the changes
from the published version.

\subsection*{Use of AI}
  Chat GPT 6.1 was used in preparing this revision. The changes described in the
  opening paragraph and  Section~\ref{sec:changes} were its suggestions. 
  In particular, it generated examples~\ref{ex:equality} and \ref{ex:conjecture}.
  The author checked the mathematics and made minor edits. He takes full
  responsibility for correctness.

\section{Preliminaries}\label{sec:prelims}

This section collects some mostly known facts formulated as needed for
the proof of Theorem~\ref{thm:main}. The first subsection treats
extensions of positive functionals on selfadjoint subspaces of matrix
spaces. Representations of positive semidefinite Hankel matrices and of
positive functionals on matrix spaces are the subjects of the second
and third subsections, respectively.

\renewcommand{\thetheorem}{\thesubsection.\arabic{theorem}}
\subsection{Extensions of positive maps}
\setcounter{theorem}{0}

There are numerous results extending positive linear functionals on
subspaces of linear spaces with a positive cone to positive functionals
on the whole space. A version attributed to Krein suffices here. A
subspace $\mathcal M$ of $\Mm$ is selfadjoint if
$\mathcal M=\mathcal M^*=\{M^*:M\in\mathcal M\}$. Let
$\mathcal M^+$ denote its cone of positive semidefinite elements. A
linear map $\rho:\mathcal M\to\C$ is positive, denoted $\rho\geq0$, if
$\rho(M)\geq0$ whenever $M\in\mathcal M^+$. For a matrix $T$, the
notation $T\geq0$ means that $T$ is positive semidefinite.

\begin{proposition}\label{prop:extension}
If $\mathcal M$ is a selfadjoint subspace of $\Mm$, if $\mathcal M$
contains a positive invertible matrix, and if $\rho:\mathcal M\to\C$ is
positive, then there exists a positive map $\rho':\Mm\to\C$ such that
$\rho'|_{\mathcal M}=\rho$.
\end{proposition}

\begin{proof}[Sketch of proof]
When $\mathcal M$ contains the identity, the result can be found in
\cite{Paulsen}. Otherwise, let $X^*X$ be a positive invertible element
of $\mathcal M$ and put $\mathcal N=X^{-*}\mathcal M X^{-1}$. Then
$\mathcal N$ is selfadjoint and contains the identity, and
$\sigma(T)=\rho(X^*TX)$ is positive on $\mathcal N$. Thus $\sigma$ has
a positive extension $\sigma'$ to $\Mm$, and
$\rho'(T)=\sigma'(X^{-*}TX^{-1})$ is a positive extension of $\rho$.
\end{proof}

Compare the following proposition with the proof of Theorem 9.8 in
\cite{Conway}.

\begin{proposition}\label{prop:optimal-extension}
Let $\mathcal M$ be a selfadjoint subspace of $\Mm$ containing a
positive invertible element. Suppose $\rho:\mathcal M\to\C$ is linear,
$\rho(T)>0$ for every nonzero $T\in\mathcal M^+$, and
$u\in\Mm^+\setminus\mathcal M$. There exist $S$ and a positive
extension $\rho'$ of $\rho$ to $\Mm$ such that
\begin{enumerate}
\item $S\in\mathcal M$ and $S-u\geq0$;
\item $\rho(S)=\inf\{\rho(T):T-u\geq0,\ T\in\mathcal M^+\}$;
\item $\rho'(u)=\rho(S)$;
\item $\rho'(u)=\sup\{\tau(u):\tau\text{ is a positive extension of }\rho\}$.
\end{enumerate}
Moreover, if $S$ satisfies \textup{(1)} and \textup{(2)} and $\widehat\rho$
is a positive extension of $\rho$, then $\widehat\rho$ satisfies
\textup{(3)} if and only if it satisfies \textup{(4)}.
\end{proposition}

\begin{proof}
The set over which the infimum is taken is nonempty because
$\mathcal M^+$ contains an invertible element, and the infimum is
bounded below by zero. Choose $S_n\in\mathcal M^+$ with $S_n-u\geq0$
and $\rho(S_n)$ converging to the infimum. If the sequence were
unbounded, a subsequence would satisfy $\|S_n\|\to\infty$ and
$S_n/\|S_n\|\to S_0\in\mathcal M^+$, with $\|S_0\|=1$. Then
$\rho(S_0)=0$, contrary to strict positivity. Thus a subsequence of
$S_n$ converges to a matrix $S$ satisfying (1) and (2).

Let $\mathcal N=\{T+\beta u:T\in\mathcal M,\ \beta\in\C\}$ and define
\[
 \sigma(T+\beta u)=\rho(T)+\beta\rho(S).
\]
This is well defined and linear because $u\notin\mathcal M$.
To check positivity, suppose $T-\beta u\geq0$. If $\beta=0$, positivity
follows from that of $\rho$. Otherwise $\beta$ is real: if it were not,
$T-T^*=(\beta-\overline\beta)u$ would imply $u\in\mathcal M$.
By scaling it suffices to consider $\beta=1$ and $\beta=-1$.
For $\beta=1$, minimality gives $\rho(T)\geq\rho(S)$, so
$\sigma(T-u)\geq0$. For $\beta=-1$, adding $S-u\geq0$ to
$T+u\geq0$ gives $T+S\geq0$, whence
\[
 \sigma(T+u)=\rho(T+S)\geq0.
\]
Proposition~\ref{prop:extension} extends $\sigma$ positively to $\Mm$,
giving $\rho'$ with $\rho'(u)=\rho(S)$.

For any positive extension $\tau$,
\[
 0\leq\tau(S-u)=\rho(S)-\tau(u).
\]
Thus $\rho'$ attains the supremum. If another extension
$\widehat\rho$ attains it, comparison with $\rho'$ gives
$\widehat\rho(u)\geq\rho(S)$, while positivity on $S-u$ gives the
reverse inequality. This proves the moreover statement.
\end{proof}

\subsection{Positive Hankel matrices}
\setcounter{theorem}{0}

A matrix $T\in\Md$ is Hankel if $T_{j,k}$ depends only on $j+k$.
Thus $T\in\Hd$ is determined by $2d+1$ complex numbers
$t_0,\ldots,t_{2d}$ through $T_{j,k}=t_{j+k}$. Every real number $s$
determines a rank-one matrix $H_s=(s^{j+k})_{j,k=0}^d\in\Hd^+$.
Let $H_\infty\in\Hd^+$ be the matrix with a single $1$ in position
$(d,d)$ and zeros elsewhere.

\begin{theorem}\label{thm:hankel}
If $T\in\Hd^+$, there exist $s_0,\ldots,s_d\in\R\cup\{\infty\}$ and
nonnegative numbers $\alpha_0,\ldots,\alpha_d$ such that
\[
 T=\sum_{j=0}^d\alpha_jH_{s_j}.
\]
\end{theorem}

Theorem~\ref{thm:hankel} is essentially proved in \cite{CurtoFialkow}.
Versions in several noncommuting variables can be found in
\cite{Helton,McCullough}.

\begin{proof}
If $T_{0,0}=0$, the fact that a zero diagonal entry of a positive
semidefinite matrix forces the corresponding row and column to vanish,
applied successively using the Hankel condition, shows that
$T=\alpha H_\infty$ for some $\alpha\geq0$.
Assume, therefore, that $T_{0,0}>0$, and let $r$ be the rank of the
leading $d\times d$ submatrix. By the positive semidefinite block
matrix criterion, there is a nonnegative $\alpha_d$ such that
$T-\alpha_dH_\infty$ is positive semidefinite and has rank $r$.
It remains Hankel and has the same rank as its leading submatrix.
The results of \cite{CurtoFialkow} give a representation of this matrix
by $r\leq d$ finite real atoms, which proves the assertion.
\end{proof}

\begin{lemma}\label{lem:atom-rank}
If $k\leq d$, $s_0,\ldots,s_k\in\R\cup\{\infty\}$ are distinct, and
$\alpha_0,\ldots,\alpha_k$ are strictly positive, then
\[
 T=\sum_{j=0}^k\alpha_jH_{s_j}
\]
has rank $k+1$.
\end{lemma}

\begin{proof}
For finite $s$, write $h_s=(1,s,\ldots,s^d)^T$, and put $h_\infty=e_d$.
The vectors $h_{s_j}$ are linearly independent by the Vandermonde
determinant. If infinity occurs, apply the same argument to the first
$d$ coordinates of the finite vectors and then to the last coordinate.
Since $H_s=h_sh_s^*$, the assertion follows.
\end{proof}

\begin{corollary}\label{cor:invertible-hankel}
There exists a positive invertible $T\in\Hd$.
\end{corollary}

\begin{proof}
Sum the matrices $H_s$ over any $d+1$ distinct finite real points.
\end{proof}

\subsection{Positive functionals on \texorpdfstring{$\Mm$}{matrix spaces}}
\setcounter{theorem}{0}

Using the trace, the dual of $\Mm$ is identified with $\Mm$. A matrix
$M\in\Mm$ determines the linear functional
\begin{equation}\label{eq:trace}
 \rho_M(T)=\tr(MT).
\end{equation}
Conversely, if $\rho:\Mm\to\C$ is linear, then $\rho=\rho_{M_\rho}$,
where
\[
 M_\rho=(\rho(E_{k,j}))_{j,k}.
\]
Here and throughout, $E_{j,k}$ is the matrix unit with $1$ in position
$(j,k)$ and zeros elsewhere. The order of the indices in the inverse
formula follows from $\rho_M(E_{j,k})=M_{k,j}$.

\begin{proposition}\label{prop:positive-density}
A linear functional $\rho:\Mm\to\C$ is positive if and only if
$M_\rho$ is positive semidefinite.
\end{proposition}

\begin{proof}
For every column vector $x$, $\rho(xx^*)=x^*M_\rho x$. Positivity on
rank-one matrices is equivalent to positivity on all positive
semidefinite matrices.
\end{proof}

\renewcommand{\thetheorem}{\thesection.\arabic{theorem}}
\section{Factorizations and positive extensions}\label{sec:2}

The polynomial $p(s)=\sum_{m=0}^{2d}p_ms^m$ determines a functional
$\phi_p:\Hd\to\C$ by
\begin{equation}\label{eq:phi}
 \phi_p(T)=\sum_{m=0}^{2d}p_mt_m,
\end{equation}
where $T_{j,k}=t_{j+k}$. Given $r(z)=\sum_{j=0}^dr_jz^j$ with
$r_j\in\C^\ell$, identify its coefficient array with the
$\ell\times(d+1)$ matrix
\begin{equation}\label{eq:coefficient-matrix}
 r=\begin{pmatrix}r_0&r_1&\cdots&r_d\end{pmatrix}.
\end{equation}

\begin{theorem}\label{thm:gram}
If $r=\sum_{j=0}^dr_jz^j$ is a factor of $p$, then $\rho_{r^*r}$ is
a positive extension of $\phi_p$. Conversely, if $\varphi:\Md\to\C$
is a positive extension of $\phi_p$, if $P$ is the unique positive
semidefinite matrix such that $\varphi=\rho_P$, and if $r^*r=P$,
then $r(z)=\sum_{j=0}^dr_jz^j$ is a factor of $p$.
\end{theorem}

\begin{proof}
For $0\leq\mu\leq2d$, let $F_\mu=\sum_{j+k=\mu}E_{j,k}$. These
matrices form a basis of $\Hd$. A polynomial $r$ is a factor of $p$
if and only if
\[
 \sum_{j+k=\mu}r_j^*r_k=p_\mu=\phi_p(F_\mu)
\]
for each $\mu$. On the other hand,
\begin{equation*}
\begin{split}
 \rho_{r^*r}(F_\mu)
 &=\sum_{j+k=\mu}(r^*r)_{k,j}
  =\sum_{j+k=\mu}(r^*r)_{j,k}\\
 &=\sum_{j+k=\mu}r_j^*r_k.
\end{split}
\tag{2.3.1}\label{eq:antidiagonal}
\end{equation*}
The middle equality interchanges $j$ and $k$. This proves both directions.
\end{proof}

There is some nonuniqueness in the correspondence between matrices $P$
such that $\rho_P$ extends $\phi_p$ and factors of $p$, since $P$ may
have many factorizations as $r^*r=P$. The coefficient inequality is
really a statement about the diagonal entries of $P$.

\section{The existence of low-rank extensions}\label{sec:3}

Throughout this section assume $p(s)>0$ for every real $s$. The following
is the main result of the section.

\begin{proposition}\label{prop:low-rank}
Let $u$ be either
\[
 u=E_{j,j},\qquad 1\leq j\leq d-1,
\]
or
\[
 u=\beta E_{m,m}+(1-\beta)E_{m+1,m+1},
 \qquad 0\leq\beta\leq1,\quad 1\leq m<d-1.
\]
There exists a unique positive semidefinite matrix $P$ with real entries
such that $\rho_P$ extends $\phi_p$ and
\[
 \rho_P(u)=\sup\{\tau(u):\tau\text{ is a positive extension of }\phi_p\}.
\]
Moreover, the rank of $P$ is at most two.
\end{proposition}

The proof occupies the remainder of the section. Including the
single-coordinate objectives explicitly also covers $d=2$.

Let $\Pp$ denote the positive semidefinite matrices $P$ such that
$\rho_P$ extends $\phi_p$. When $P\in\Pp$ has rank one or two, there
are canonical choices for a corresponding factorization as in
Theorem~\ref{thm:gram}. If $P$ has rank one, factor $P=r^*r$, with $r$
a row vector, and choose $r_d=1$. This is possible because
$P_{d,d}=p_{2d}=1$, and gives a unique monic scalar factor.
If $P$ has rank two and real entries, the Cholesky algorithm applied
from the bottom up uniquely determines real column vectors $v,w$ with
$v_d=1$, $w_d=0$, and the last nonzero entry of $w$ positive, such that
\begin{equation}\label{eq:real-gram}
 P=vv^*+ww^*.
\end{equation}
Writing $v(z)=\sum_jv_jz^j$ and $w(z)=\sum_jw_jz^j$ generates two
distinct monic scalar factors of $p$, namely $v(z)\mp iw(z)$.
Conversely, if $r=v-iw$ is a monic scalar factor, with $v,w$ real
coefficient vectors, then the matrix in \eqref{eq:real-gram} belongs
to $\Pp$, has real entries, and has rank at most two. If $r$ is the
outer or $*$-outer factor, then $w_{d-1}\neq0$ unless $p$ has only
real roots.

\begin{lemma}\label{lem:finite}
The set of elements of $\Pp$ with rank at most two and real entries
is finite.
\end{lemma}

\begin{proof}
The map sending a monic scalar factor $v-iw$ to $vv^*+ww^*$ is onto
this set. There are only finitely many monic scalar factors of $p$.
\end{proof}

\begin{lemma}\label{lem:segment}
Suppose $P_1,P_2\in\Pp$ have real entries, $P_1$ has rank two, and
$P_2$ has rank at most two. Either $P_1=P_2$, or, for every
$0<\gamma<1$, the matrix $\gamma P_1+(1-\gamma)P_2$ has rank
greater than two.
\end{lemma}

\begin{proof}
If one such convex combination has rank two, positivity implies
$\ran P_2\subseteq\ran P_1$. Consequently every interior convex
combination has rank two and real entries. If $P_1\neq P_2$, these
give infinitely many distinct matrices, contrary to Lemma~\ref{lem:finite}.
\end{proof}

\begin{lemma}\label{lem:real-rank-one}
There is at most one matrix in $\Pp$ with rank one and real entries.
\end{lemma}

\begin{proof}
Such a matrix corresponds to a monic scalar factor $r$ with real
coefficients, and $r^2=p$. If $a$ is another such factor, then
$(a-r)(a+r)=0$. Since both are monic, $a=r$, and their Gram matrices
are equal.
\end{proof}

\begin{lemma}\label{lem:consecutive}
If $f(s)=\sum_{j=0}^df_js^j$ is real-valued on $\R$, has at least
$d$ distinct real roots, and $f_m=f_{m+1}=0$ for some $0\leq m<d$,
then $f$ is identically zero.
\end{lemma}

\begin{proof}
Rolle's theorem gives at least $d-m$ distinct real roots of $f^{(m)}$.
The two zero coefficients give a double root at zero. If $f^{(m)}$
were nonzero, its roots counted with multiplicity would therefore
exceed its degree, which is at most $d-m$. Thus $f^{(m)}=0$.
The degree bound and the original root count now give $f=0$.
\end{proof}

\begin{lemma}\label{lem:almost-consecutive}
If $f(s)=\sum_{j=0}^df_js^j$ is real-valued on $\R$, has at least
$d-1$ distinct real roots, and $f_m=f_{m+1}=0$ for some $0<m<d$,
then $f$ is identically zero.
\end{lemma}

\begin{proof}
Suppose $f\neq0$. Its degree is at least $d-1$. If its degree is
$d-1$ and $m=d-1$, its leading coefficient would vanish. If its
degree is $d-1$ and $m<d-1$, apply Lemma~\ref{lem:consecutive} with
$d-1$ in place of $d$ to obtain a contradiction.

It remains to consider degree $d$. All its roots are real, and either
they are distinct or exactly one has multiplicity two. Thus $f'$ has
$d-1$ distinct real roots. Its coefficients in positions $m-1$ and
$m$ vanish, so Lemma~\ref{lem:consecutive}, applied to $f'$, gives
$f'=0$, again a contradiction.
\end{proof}

The hypotheses of Proposition~\ref{prop:low-rank} are in force for the
remainder of the section. By Theorem~\ref{thm:hankel}, strict positivity
of $p$ and $p_{2d}=1$ imply $\phi_p(T)>0$ for every nonzero
$T\in\Hd^+$. Indeed, $\phi_p(H_s)=p(s)>0$ for finite real $s$ and
$\phi_p(H_\infty)=1$. Since $u\notin\Hd$ and $u\geq0$,
Proposition~\ref{prop:optimal-extension} gives $S\in\Hd^+$ with
$S-u\geq0$ and
\begin{equation}\label{eq:dual-minimum}
 \phi_p(S)=\inf\{\phi_p(T):T\in\Hd^+,\ T-u\geq0\}.
\end{equation}
The rank of $S-u$ is estimated separately for a single-coordinate
objective and for a nontrivial convex combination of adjacent ones.

\Needspace{5\baselineskip}
\begin{lemma}\label{lem:rank-one-objective}
If $u=E_{m,m}$ and $1\leq m<d$, then $\rank S\geq d$.
\end{lemma}

\begin{proof}
Suppose $k=\rank S<d$. By Theorem~\ref{thm:hankel} and
Lemma~\ref{lem:atom-rank}, after discarding zero weights and combining
repeated atoms, write
\begin{equation*}
 S=\sum_{j=1}^k\alpha_jH_{s_j},
 \qquad \alpha_j>0,
 \tag{3.9.1}\label{eq:kernel-atoms}
\end{equation*}
with distinct $s_j\in\R\cup\{\infty\}$. Identify a coefficient vector
$x$ with $x(s)=\sum_{j=0}^dx_js^j$. Then $x\in\ker S$ exactly when
$x$ vanishes at every finite atom and, if infinity is an atom, $x_d=0$.
Also, $S\geq E_{m,m}$ implies $x_m=0$ for every $x\in\ker S$.

If all atoms are finite, choose a real polynomial $g$ of degree $d-1$
with distinct real roots containing all the atoms. Both $g$ and $sg$
belong to $\ker S$, so $g_m=g_{m-1}=0$. Applying
Lemma~\ref{lem:consecutive} with degree bound $d-1$ gives a
contradiction.

If infinity is an atom, there are $k-1\leq d-2$ finite atoms. Choose
$g$ of degree $d-2$ with distinct real roots containing these atoms.
Again $g,sg\in\ker S$ and $g_m=g_{m-1}=0$, with coefficients beyond
the degree understood to be zero. If $m\leq d-2$,
Lemma~\ref{lem:consecutive} with degree bound $d-2$ gives a
contradiction. If $m=d-1$, the equation $g_{m-1}=0$ contradicts the
nonzero leading coefficient of $g$.
\end{proof}

\begin{lemma}\label{lem:rank-two-objective}
Suppose $0<\beta<1$ and $0<m<d-1$. If
$u=\beta E_{m,m}+(1-\beta)E_{m+1,m+1}$, then $\rank S=d+1$.
\end{lemma}

\begin{proof}
Suppose $k=\rank S\leq d$ and use the representation
\eqref{eq:kernel-atoms}. Since $S\geq u$, every $x\in\ker S$
satisfies $x_m=x_{m+1}=0$.

If all atoms are finite, complete them to $d$ distinct real points and
let $f$ be the monic degree-$d$ polynomial with these roots. Then
$f\in\ker S$, contradicting Lemma~\ref{lem:consecutive}.
If infinity is an atom, complete the finite atoms to $d-1$ distinct
real points and use their monic degree-$(d-1)$ polynomial. Its
coefficient in position $d$ is zero, so it too belongs to $\ker S$.
Since $m<d-1$, Lemma~\ref{lem:consecutive} again gives a contradiction.
\end{proof}

\begin{lemma}\label{lem:complementarity}
If $P\in\Pp$ and $\rho_P(u)=\phi_p(S)$, then $\rank P\leq2$.
\end{lemma}

\begin{proof}
For a single-coordinate objective, Lemma~\ref{lem:rank-one-objective}
and $\rank u=1$ give $\rank(S-u)\geq d-1$. For a nontrivial
adjacent-coordinate objective, Lemma~\ref{lem:rank-two-objective}
and $\rank u=2$ give the same bound. Moreover,
\begin{equation*}
 0=\rho_P(S-u)=\tr(P(S-u)).
 \tag{3.11.1}\label{eq:complementarity}
\end{equation*}
Since both matrices are positive semidefinite, this implies
$\ran P\subseteq\ker(S-u)$, which has dimension at most two.
\end{proof}

\begin{proof}[Proof of Proposition~\ref{prop:low-rank}]
Propositions~\ref{prop:optimal-extension} and
\ref{prop:positive-density} give $Q\in\Pp$ such that
$\rho_Q(u)=\phi_p(S)$. Since $\rho_Q$ extends $\phi_p$,
\begin{equation*}
 p_m=\sum_{j+k=m}Q_{j,k},\qquad 0\leq m\leq2d.
 \tag{3.1.1}\label{eq:gram-constraints}
\end{equation*}
All $p_m$ are real, so $\overline Q\in\Pp$. The objective $u$ is
real and diagonal, and hence
$\rho_{\overline Q}(u)=\rho_Q(u)=\phi_p(S)$. Therefore
$P=(Q+\overline Q)/2$ is a real maximizing matrix in $\Pp$.
Lemma~\ref{lem:complementarity} gives $\rank P\leq2$.

If $R\in\Pp$ is another real maximizer, then every convex combination
$\gamma P+(1-\gamma)R$ is a real maximizer and has rank at most two
by Lemma~\ref{lem:complementarity}. If either $P$ or $R$ has rank two,
Lemma~\ref{lem:segment} gives $P=R$. Otherwise both have rank one,
and Lemma~\ref{lem:real-rank-one} gives the same conclusion.
\end{proof}

\section{The extremal property}\label{sec:4}

\begin{proof}[Proof of Theorem~\ref{thm:main}]
Write the outer factor in terms of its real and imaginary coefficient
vectors as $q=a-ib$, and let $Q=aa^*+bb^*$ as in
\eqref{eq:real-gram}. If $P\in\Pp$ is real and has rank at most two,
let $r=v-iw$ be a corresponding monic scalar factor.
Because $p$ is strictly positive, all $\beta_j$ in the introduction
are positive. For suitable signs $\varepsilon_j\in\{-1,1\}$,
\[
 |r_{d-1}|^2
 =\left(\sum_j\alpha_j\right)^2
  +\left(\sum_j\varepsilon_j\beta_j\right)^2
 \leq\left(\sum_j\alpha_j\right)^2+\left(\sum_j\beta_j\right)^2
 =|q_{d-1}|^2.
\]
Equality holds exactly when all signs agree, that is, when $r=q$ or
$r=q^*$. Thus $P_{d-1,d-1}\leq Q_{d-1,d-1}$, with equality only
when $P=Q$. Proposition~\ref{prop:low-rank}, with $u=E_{d-1,d-1}$,
now gives the coefficient inequality at $m=d-1$ and identifies $Q$
as the unique real maximizer.

Arguing by downward induction, suppose $Q$ is the unique real maximizer
for $E_{m+1,m+1}$, where $1\leq m<d-1$. For $0\leq\beta\leq1$,
put $u_\beta=\beta E_{m,m}+(1-\beta)E_{m+1,m+1}$, and let $P_\beta$
be the unique real matrix in $\Pp$ satisfying
\begin{equation}\label{eq:maximizers}
 \rho_{P_\beta}(u_\beta)
 =\sup\{\tau(u_\beta):\tau\text{ is a positive extension of }\phi_p\}.
\end{equation}
These matrices exist by Proposition~\ref{prop:low-rank}; each has
rank at most two, and $P_0=Q$.

For $\delta\in[0,1]$, let $C_\delta=\{\beta:P_\beta=P_\delta\}$.
Any two such sets coincide or are disjoint. They are closed: if
$\beta_n\in C_\delta$ and $\beta_n\to\beta_0$, then
\begin{equation}\label{eq:closed-classes}
 \rho_{P_\delta}(u_{\beta_n})
 =\rho_{P_{\beta_n}}(u_{\beta_n})
 \geq\rho_{P_{\beta_0}}(u_{\beta_n}).
\end{equation}
Pass to the limit. Since $P_{\beta_0}$ maximizes the objective at
$\beta_0$, equality must hold, so $P_\delta$ also maximizes that
objective. Uniqueness in Proposition~\ref{prop:low-rank} gives
$P_\delta=P_{\beta_0}$, and hence $\beta_0\in C_\delta$.

By Lemma~\ref{lem:finite}, only finitely many matrices $P_\beta$ occur.
Thus $[0,1]$ is a finite union of disjoint nonempty closed sets
$C_\delta$. Connectedness implies that all these sets coincide.
Consequently $P_1=P_0=Q$. This proves the inequality for $m$ and
shows that $Q$ is the unique real maximizer for $E_{m,m}$, completing
the induction. Proposition~\ref{prop:low-rank} takes the supremum over
all positive extensions, so the inequalities hold for arbitrary
vector-valued factors, not just those with real Gram matrices.

It remains to identify scalar equality cases. First assume $r$ is
monic. Its Gram matrix $r^*r$ has real part $vv^*+ww^*$, where
$r=v-iw$, $v_d=1$, and $w_d=0$. Equality at an interior coefficient
makes this real part a maximizer, and therefore
\[
 vv^*+ww^*=Q=aa^*+bb^*.
\]
Comparing last columns gives $v=a$, since $a_d=1$ and $b_d=0$.
Thus $ww^*=bb^*$, so $w=b$ or $w=-b$. It follows that $r=q$ or
$r=q^*$. Finally, every scalar factor has $|r_d|=1$; dividing by
$r_d$ gives the stated unimodular alternatives. The converse is
immediate.
\end{proof}

The strict positivity hypothesis can be removed from the coefficient
inequality, but not from the equality conclusion in the form just proved.

\begin{corollary}\label{cor:nonnegative}
Suppose $p(s)\geq0$ for every real $s$. If $r$ is any factor of $p$,
then $r_m^*r_m\leq|q_m|^2$ for $1\leq m\leq d-1$.
\end{corollary}

\begin{proof}
For $\delta>0$, let $q_\delta$ be the monic outer factor of $p+\delta$.
Continuity of roots implies that $q_\delta$ converges coefficientwise
to $q$ as $\delta\downarrow0$. More explicitly, the roots of
$p+\delta$, and hence those of $q_\delta$, remain bounded. Every
subsequential coefficient limit is monic, has all its roots in the
closed lower half-plane, and has product with its $*$-polynomial equal
to $p$. Uniqueness of the monic outer factor identifies that limit as $q$.

If $P\in\Pp$, then $P+\delta E_{0,0}\in\mathcal P_{p+\delta}$.
Theorem~\ref{thm:main} therefore gives
\begin{equation}\label{eq:limiting-inequality}
 P_{m,m}=(P+\delta E_{0,0})_{m,m}
 \leq |(q_\delta)_m|^2,\qquad 1\leq m\leq d-1.
\end{equation}
Let $\delta\downarrow0$ and apply Theorem~\ref{thm:gram}.
\end{proof}

\begin{example}[Equality for a nonnegative polynomial]\label{ex:equality}
The equality conclusion of Theorem~\ref{thm:main} is false if its
hypothesis is replaced by $p(s)\geq0$. Indeed, let
\[
 p(s)=s^2(s^2+1)(s^2+4)=s^6+5s^4+4s^2.
\]
Its monic outer factor is
\[
 q(z)=z(z+i)(z+2i)=z^3+3iz^2-2z.
\]
The monic scalar factor
\[
 r(z)=z(z+i)(z-2i)=z^3-iz^2+2z
\]
satisfies $\overline{r(s)}r(s)=p(s)$ for real $s$ and
$|r_1|=2=|q_1|$, although $r\neq q$ and $r\neq q^*$.
Since both factors are monic, allowing unimodular constants does not
remove the counterexample. The equality coefficient is nonzero.
Thus the limiting argument proves the inequality but does not preserve
the classification of equality cases.

The same polynomial also illustrates why the equality conclusion cannot
be passed from strictly positive to nonnegative polynomials by taking
limits. Put $B=\sqrt{3+2\sqrt5}$, and let
\[
 q(z)=z^2+iBz-\sqrt5,
 \qquad
 f(z)=z^2+\frac{3+i\sqrt{11}}2.
\]
The first polynomial is the monic outer factor of $p$, while the second
is another monic scalar factor, with $f^*f=p$.
For $\varepsilon>0$, define
\[
 \begin{aligned}
 p_\varepsilon(s)&=(s^2+\varepsilon^2)p(s)>0,\\
 q_\varepsilon(z)&=(z+i\varepsilon)q(z),
 &r_\varepsilon(z)&=(z+i\varepsilon)f(z).
 \end{aligned}
\]
Then $q_\varepsilon$ is the monic outer factor of $p_\varepsilon$ and
$r_\varepsilon$ is a monic scalar factor. Their linear coefficients
satisfy
\[
 |(q_\varepsilon)_1|^2-|(r_\varepsilon)_1|^2
   =(\sqrt5+B\varepsilon)^2-5>0.
\]
This strictly positive gap tends to zero as $\varepsilon\downarrow0$.
The limiting polynomial is $\widehat p(s)=s^2p(s)\geq0$, with monic
factors $zq$ and $zf$, and
\[
 |(zf)_1|^2=5=|(zq)_1|^2,
 \qquad zf\notin\{zq,(zq)^*\}.
\]
\qed\end{example}

\section{Remarks}\label{sec:5}

A variant of the proof of Theorem~\ref{thm:main} proves the following
version of the familiar extremal property in the upper half-plane.

\begin{proposition}\label{prop:pointwise}
Suppose $p(s)\geq0$ for every real $s$. If $r$ is any factor of $p$
and $z$ is in the upper half-plane, then
\[
 r(z)^*r(z)\leq|q(z)|^2.
\]
\end{proposition}

\begin{proof}
First assume $p(s)>0$ on $\R$, and fix $z$ in the upper half-plane.
Let $u=(z^j\overline z^{\,k})_{j,k=0}^d$. This is positive semidefinite
of rank one and is not Hankel. Proposition~\ref{prop:optimal-extension}
gives $S\in\Hd^+$ with $S-u\geq0$ and
\begin{equation*}
 \phi_p(S)=\sup\{\tau(u):\tau\text{ is a positive extension of }\phi_p\}.
 \tag{5.1.1}\label{eq:pointwise-dual}
\end{equation*}
The supremum is attained.

We claim $\rank S=d+1$. Otherwise write $S$ as a sum of exactly
$\rank S\leq d$ distinct atoms as in \eqref{eq:kernel-atoms}, and
let $g$ be the monic real polynomial whose roots are its finite atoms.
If infinity is absent, $\deg g=\rank S\leq d$. If infinity is present,
$\deg g=\rank S-1\leq d-1$. In either case the coefficient vector
of $g$ belongs to $\ker S$. Since $S\geq u$, it also belongs to
$\ker u$, so $g(\overline z)=0$. This is impossible, since all roots
of $g$ are real. Thus $S$ has full rank.

Since $\rank u=1$, we have $\rank(S-u)\geq d$. If $P\in\Pp$ attains
the supremum, then $\tr(P(S-u))=0$, and positivity gives
$\rank P\leq1$. It has rank one because $P_{d,d}=1$.
Theorem~\ref{thm:gram} therefore identifies a scalar factor attaining
the supremum. For any scalar factor, the inequality
$|z-z_j^+|\leq|z-z_j^-|$ for $z$ in the upper half-plane shows directly
that its modulus is at most $|q(z)|$.
Finally, if $P=r^*r$, then
$\rho_P(u)=r(z)^*r(z)$, which proves the claim under strict positivity.

For general nonnegative $p$, use $P+\delta E_{0,0}$ as in Section 4.
Its value at $u$ is $r(z)^*r(z)+\delta$, so
$r(z)^*r(z)+\delta\leq|q_\delta(z)|^2$.
Letting $\delta\downarrow0$ proves the result.
\end{proof}

There is also a direct proof. If a real zero of $p$ has multiplicity
$2h$, every component of $r$ vanishes there to order at least $h$;
this follows by comparing the first nonzero Taylor terms in the sum
of squared moduli. Thus the vector rational function $F=r/q$ has
removable singularities at the real zeros of $q$. It is analytic in
the upper half-plane, continuous on its compactified boundary, has
$\|F(s)\|=1$ on the real line, and tends to the unit vector $r_d$ at
infinity. Apply the scalar maximum principle to $\eta^*F$, for every
unit vector $\eta$, to obtain $\|F(z)\|\leq1$.

It is tempting to ask whether every positive extension of a positive
functional on $\Hd$ is a convex combination of rank-one positive
extensions of the same functional. Such a decomposition would imply
the coefficient inequality directly from the scalar case. The following
example shows that this is false, even for strictly positive quartics.

\begin{example}[A rank-two extreme positive extension]\label{ex:conjecture}
Let
\[
 R=\begin{pmatrix}1&0&1\\2i&1&0\end{pmatrix},\qquad
 P=R^*R=
 \begin{pmatrix}
 5&-2i&1\\
 2i&1&0\\
 1&0&1
 \end{pmatrix}.
\]
Then $P\geq0$, $\rank P=2$, and, for $v(s)=(1,s,s^2)^T$,
\[
 v(s)^*Pv(s)=|s^2+1|^2+|s+2i|^2=s^4+3s^2+5=:p(s)>0.
\]
Thus $P\in\mathcal P_p$, and $\rho_P$ is a positive extension of
$\phi_p$.

In fact $P$ is an extreme point of $\mathcal P_p$. Suppose
$P=(P_1+P_2)/2$ with $P_1,P_2\in\mathcal P_p$. If $x\in\ker P$,
positivity gives $P_1x=P_2x=0$. Consequently $D=P_1-P$ is supported
on $\ran P=\ran R^*$, and, since $R$ has full row rank, $D$ has the form
\[
 D=R^*HR,\qquad
 H=\begin{pmatrix}a&c+ie\\c-ie&b\end{pmatrix},
 \quad a,b,c,e\in\R.
\]
The anti-diagonal sums of $D$ vanish, so
\[
 0=v(s)^*Dv(s)
  =a(s^2+1)^2+b(s^2+4)+2c(s^3+s)-4e(s^2+1).
\]
The coefficients of $s^4$ and $s^3$ give $a=c=0$. The coefficients
of $s^2$ and $1$ then give $b-4e=0$ and $4b-4e=0$, whence $b=e=0$.
It follows that $D=0$ and $P_1=P_2=P$.

Since $P$ is extreme and has rank two, it cannot be a convex combination
of rank-one elements of $\mathcal P_p$. Thus the proposed rank-one
decomposition fails. This does not conflict with
Proposition~\ref{prop:low-rank}, which concerns real maximizers of
particular objectives and asserts rank at most two, not rank one.
\qed
\end{example}

For the unit circle there is an analogue of Proposition~\ref{prop:pointwise}
that generalizes the classical result found in \cite{RosenblumRovnyak}.

\section{Differences from the published version}\label{sec:changes}

The organization and main argument of the published paper~\cite{Published}
have been retained. Corrections and other changes are as follows.
\begin{enumerate}
\item The original assumption that $p\geq0$ has been replaced by $p>0$
in Theorem~\ref{thm:main}. That $p>0$ can be relaxed to $p\geq0$ in
the first part of the theorem, the coefficient by coefficient inequality,
is now stated separately as Corollary~\ref{cor:nonnegative}.
Example~\ref{ex:equality} shows that the equality in the
moreover part can fail when $p$ is only nonnegative. The introductory
statement about equality for the linear and next-to-leading coefficients
has been corrected in the same way.  The published version incorrectly claimed
the non-negative case followed from the positive case by taking a limit.
This limit preserves the coefficient by coefficient inequality, but not the uniqueness 
statement. See the discussion at the end of Example~\ref{ex:equality}.
\item The scalar equality statement now allows multiplication of $q$ or
$q^*$ by a complex constant of modulus one. This is necessary because
a scalar factor was not required to be monic. For monic scalar factors,
the conclusion is still $r=q$ or $r=q^*$.
\item In Section 1.3, the formula recovering a matrix from its trace
functional the order of the indices was reversed and has been corrected to
$M_\rho=(\rho(E_{k,j}))_{j,k}$. The indices must occur in this order
because $\tr(ME_{j,k})=M_{k,j}$. The correspondence between factors
and positive extensions in Theorem~\ref{thm:gram} is unchanged.
\item The introductory statement about representing positive Hankel
matrices by a selfadjoint matrix has been corrected to include the omitted 
atom at infinity as appeared in the body of the original paper. 
 The proof of Theorem~\ref{thm:hankel} now also
includes the case $T_{0,0}=0$.
\item Proposition~\ref{prop:low-rank} now explicitly includes maximization
of a single diagonal entry. This supplies the stated result needed to
start the proof when $d=2$. The proofs of
Lemmas~\ref{lem:rank-one-objective} and \ref{lem:rank-two-objective}
have been shortened and include the cases where there is an atom is at infinity.
The proof of Lemma~\ref{lem:almost-consecutive} now treats polynomials
of degree $d-1$ as well as degree $d$. The use of uniqueness after
\eqref{eq:closed-classes} has also been explained explicitly.
\item In the proof of Proposition~\ref{prop:pointwise}, the matrix $S$
is now chosen from the correct space of positive Hankel matrices. A
short argument shows that $S$ has full rank and covers all the cases
left implicit in the original proof. The passage to nonnegative $p$
has been included, and a direct proof using the maximum principle has
been added.
\item The conjecture at the end of the published paper proposed that
every positive extension could be written as a convex combination of
rank-one positive extensions of the same functional. It has been
replaced by Example~\ref{ex:conjecture}, which disproves it even for
the strictly positive polynomial $p(s)=s^4+3s^2+5$. The example gives
a rank-two extreme positive extension, which cannot have the proposed
decomposition. This conjecture was not used in the proof of
Theorem~\ref{thm:main}.
\end{enumerate}
Other small changes include specifying that the symmetric functions in
Corollary~\ref{cor:symmetric} are the elementary symmetric functions,
noting that repeated root pairs can give the same scalar factor from
different labeled choices, and correcting local notation errors.

The principal numbering through Section 3, equations (4.1), (4.2), and
(4.4), and Proposition 5.1 are retained. Corollary 4.3, Examples 4.5 and
5.2, and the present section are additions.

%\clearpage

\end{document}